\documentclass[11pt,reqno]{amsart}
\usepackage{cmap}
\usepackage[T1]{fontenc}
\usepackage{lmodern}
\usepackage{amsmath,amssymb,amsthm,mathtools}
\usepackage[margin=1.1in]{geometry}
\usepackage{microtype}
\usepackage{enumitem}
\usepackage{xcolor}
\usepackage[colorlinks=true,linkcolor=blue,citecolor=blue,urlcolor=blue]{hyperref}

\newtheorem{theorem}{Theorem}[section]
\newtheorem{proposition}[theorem]{Proposition}
\newtheorem{lemma}[theorem]{Lemma}
\newtheorem{corollary}[theorem]{Corollary}
\newtheorem*{theoremA}{Theorem A}
\newtheorem*{theoremB}{Theorem B}
\newtheorem*{theoremC}{Theorem C}
\theoremstyle{definition}

\newtheorem{remark}[theorem]{Remark}
\newtheorem*{remark*}{Remark}
\newtheorem*{example*}{Example}

\newcommand{\C}{\mathcal C}
\newcommand{\D}{\mathcal D}
\newcommand{\Zc}{\mathcal Z}
\renewcommand{\Vec}{\mathrm{Vec}}
\newcommand{\Rep}{\mathrm{Rep}}
\newcommand{\FP}{\mathrm{FP}}
\newcommand{\FPdim}{\operatorname{FPdim}}
\newcommand{\Gr}{\mathrm{Gr}}
\newcommand{\End}{\mathrm{End}}
\newcommand{\Hom}{\mathrm{Hom}}
\newcommand{\Id}{\mathrm{Id}}
\newcommand{\Irr}{\mathrm{Irr}}
\newcommand{\Aut}{\mathrm{Aut}}
\newcommand{\Ind}{\mathrm{Ind}}
\newcommand{\one}{\mathbf 1}
\newcommand{\tC}{\widetilde{\C}}
\newcommand{\Ec}{\mathcal E}
\newcommand{\sgn}{\one_-}
\DeclareMathOperator{\Gal}{Gal}
\newcommand{\id}{\mathrm{id}}

\begin{document}

\title[Tensor categories of prime Frobenius--Perron dimension]{Tensor categories of prime Frobenius--Perron dimension}

\author{Pavel Etingof}
\address{Department of Mathematics,
Massachusetts Institute of Technology
\newline
77 Massachusetts Avenue,
Cambridge, MA 02139,
USA
}
\email{etingof@math.mit.edu}

\author{Shlomo Gelaki}
\address{Department of Mathematics,
Iowa State University
\newline Ames, IA 50011, USA}
\email{gelaki@iastate.edu}

\author{Dmitri Nikshych}
\address{Department of Mathematics,
University of New Hampshire
\newline Durham, NH 03824, USA}
\email{ Dmitri.Nikshych@unh.edu}

\author{Victor Ostrik}
\address{Department of Mathematics,
University of Oregon
\newline
Eugene, OR 97403, USA
}
\email{vostrik@uoregon.edu}


\begin{abstract}
We prove that every finite tensor category of prime
Frobenius--Perron dimension $p$ over an algebraically closed
field $\Bbbk$ of characteristic zero is semisimple and hence
equivalent to $\Vec^\omega_{\mathbb Z/p}$ for some
$\omega\in H^3(\mathbb Z/p,\Bbbk^\times)$.
This settles \cite[Conjecture~9.14.8]{EGNO}.
For factorizable pivotal finite tensor categories, we extend
the notions of the Frobenius--Perron object and formal codegree
from the fusion case and prove an arithmetic identity relating them.
We also show that every braided finite tensor category whose
Frobenius--Perron dimension has odd norm contains a simple
projective object. Finally, a unimodular finite tensor category
$\C$ of odd integer Frobenius--Perron dimension $n$ admits a
pivotal structure if its Drinfeld center contains a simple
projective object $W$ with $\gcd(\FPdim W,n)=1$.
\end{abstract}

\maketitle

\centerline{\bf To Dave Benson on his 70th birthday with admiration} 

\setcounter{tocdepth}{1}
\tableofcontents

\section{Introduction}\label{sec:intro}

\subsection{The main theorem} 
Throughout the paper, $\Bbbk$ is an algebraically closed field of
characteristic zero. In 1975, I.~Kaplansky conjectured that every
Hopf algebra of prime dimension $p$ over $\Bbbk$ is isomorphic to
the group algebra $\Bbbk[\mathbb Z/p]$. G.~I.~Kac had already
proved the corresponding result for finite ring groups (i.e., in modern language, $C^*$-Hopf algebras), \cite{K}.
In 1994, Y.~Zhu \cite{Z} observed that Kac's argument extends to
semisimple Hopf algebras and proved the conjecture in full
generality using results of Larson and Radford on the square
of the antipode \cite{LR1,LR2}.
For fusion categories, the corresponding classification
was obtained in \cite[Corollary~8.30]{ENO05}:
a fusion category of prime Frobenius--Perron dimension $p$
over $\Bbbk$ is equivalent to the category 
$\Vec^\omega_{\mathbb Z/p}(\Bbbk)$ of $\mathbb Z/p$-graded $\Bbbk$-vector spaces with 
associativity determined by a class $\omega\in H^3(\mathbb Z/p,\Bbbk^\times)\cong \mathbb Z/p$. 
In \cite[Conjecture~9.14.8]{EGNO} we conjectured that every finite
tensor category of prime Frobenius--Perron dimension is semisimple,
which would unify these two results.\footnote{It was shown in \cite[Proposition~7.1]{E}
that a counterexample to this conjecture would have to contain at least four simple
objects and satisfy $p\geq37$.} Our main result proves this conjecture.

\begin{theoremA}
Let $\C$ be a finite tensor category over $\Bbbk$, and suppose
that $\FPdim\C=p$ is prime. Then $\C$ is semisimple and
equivalent to $\Vec^\omega_{\mathbb Z/p}$ for some
$\omega\in H^3(\mathbb Z/p,\Bbbk^\times)$.
\end{theoremA}

\begin{corollary}\label{cor:quasihopf}
Every quasi-Hopf algebra of prime dimension $p$ over $\Bbbk$ 
is twist equivalent to $\Bbbk[\mathbb Z/p]$ with
associator given by a $3$-cocycle.
\end{corollary}

The proof of Theorem~A proceeds from arithmetic properties
of central characters to pivotality and then to
semisimplicity.

\begin{remark} There exist non-semisimple Hopf algebras of dimension $p$ in characteristic $p$, 
namely $\overline{\Bbb F}_p[x]/(x^p)$, where $\Delta(x)=x\otimes 1+1\otimes x$ or 
$\Delta(x)=x\otimes 1+1\otimes x+x\otimes x$ (i.e., $\mathcal O(\alpha_p)$ and $\mathcal O(\mu_p)$). 
However, we are not aware of counterexamples to Theorem A in characteristic $\ell\ne p$.
\end{remark} 

\subsection{Simple projective objects and pivotality}
For an algebraic integer $\alpha$, by its \emph{norm} we mean
$N_{\mathbb Q(\alpha)/\mathbb Q}(\alpha)$. In particular, an
integer has odd norm precisely when it is odd.

\begin{theoremB}
Every braided finite tensor category over $\Bbbk$ whose
Frobenius--Perron dimension has odd norm contains a simple
projective object. In particular, this holds for the Drinfeld
center of any finite tensor category whose Frobenius--Perron
dimension has odd norm.
\end{theoremB}

Under this norm hypothesis, Theorem~B removes the assumptions of
factorizability and pivotality from the existence theorem for
simple projective objects of Gainutdinov and Runkel
\cite[Theorem~1.2]{GR},
which extends the corresponding result for factorizable ribbon Hopf algebras
due to Cohen and Westreich \cite[Corollary~3.6]{CW}.

Recall that a finite tensor category has the \emph{Chevalley property}
if the tensor product of any two simple objects is semisimple.
For braided finite tensor categories whose Frobenius--Perron
dimension has odd norm, Theorem~B implies that this property is equivalent
to semisimplicity (Corollary~\ref{cor:odd-chevalley}).

We also prove the following pivotality criterion.

\begin{theoremC}
Let $\C$ be a unimodular finite tensor category of odd integer
Frobenius--Perron dimension $n$. If $\Zc(\C)$
contains a simple projective object $W$ such that
$\gcd(\FPdim W,n)=1$, then $\C$ admits a pivotal structure.
\end{theoremC}

Theorem~C may be viewed as a categorical counterpart of the
following observation used in Zhu's proof \cite{Z}.
If $H$ is a Hopf algebra of odd dimension and both $H$ and
$H^*$ are unimodular, then $S^2=\id$. Indeed, Radford's
formula \cite{R} gives $S^4=\id$, whence
$\operatorname{Tr}(S^2)\ne0$ by parity.
Thus $H$ is semisimple and $S^2=\id$ by \cite{LR1,LR2}.

Theorems~B and~C are proved in Section~\ref{sec:pivotality}.

\subsection{The Frobenius--Perron object and the codegree identity}
Our argument uses the central characters of simple projective objects in a
factorizable pivotal finite tensor category $\D$, studied in Sections~\ref{sec:chars} and~\ref{sec:identity}.
Namely, let $\Gr(\D)$ denote the Grothendieck ring of $\D$.
Gainutdinov and Runkel showed that partial pivotal traces
of the monodromy (squared braiding) define an algebra embedding
$\Gr(\D)\otimes_{\mathbb Z}\Bbbk\hookrightarrow\End(\Id_\D)$
\cite{GR}.
Using their results on the images of projective classes
under this embedding, we establish a bijection between
isomorphism classes of simple projective objects of $\D$
and characters of $\Gr(\D)$ with nonzero codegree
(Proposition~\ref{prop:nonzero-codegree}), where
the codegree is defined using the Cartan matrix.

In particular, there is a unique (up to isomorphism)
simple projective object $Q_0$ whose central character
is the Frobenius--Perron character of $\Gr(\D)$.
We call $Q_0$ the \emph{Frobenius--Perron object} of $\D$.
It generalizes the distinguished simple object
used in the proof of \cite[Proposition~8.22]{ENO05}
to compare global and Frobenius--Perron dimensions.

In the nonsemisimple case, both pivotal traces of every endomorphism
of a projective object vanish. In particular, both pivotal dimensions
of $Q_0$ vanish. We therefore use the modified traces of \cite{GKP,GR} instead.
Namely, using a symmetry property of these traces
\cite[Lemma~4.5]{GR}, we obtain the identity
\begin{equation}\label{eq:intro-identity}
\frac{f_V}{\FPdim\D}
=\frac{\omega_V(Q_0)\omega_V(Q_0^*)}{(\FPdim V)^2},
\end{equation}
where $\omega_V$ is the central character of a simple
projective object $V$ and $f_V$ is the codegree of $\omega_V$
(Proposition~\ref{prop:codegree-identity}).
In the semisimple ribbon case, \eqref{eq:intro-identity} is
equivalent to the classical relation
\eqref{eq:dimension-identity} between categorical
and Frobenius--Perron dimensions.
The passage from categorical dimensions to codegrees
allows us to extend this relation to the nonsemisimple case.

Combining \eqref{eq:intro-identity} with estimates on character
values, we obtain Proposition~\ref{prop:arithmetic}.
In particular, it follows that if $\D$ is an integral factorizable pivotal
category and the Frobenius--Perron
dimensions of $V$ and $\D$ are relatively prime, then
the codegree of $\omega_V$ equals $\FPdim\D$ and
$\omega_V$ is obtained from the Frobenius--Perron
character by twisting with a tensor automorphism of
the identity functor.

\subsection{Outline of the proof}
In Section~\ref{sec:pivotality} we work with the center of
the pivotalization of a unimodular finite tensor category $\C$.
An argument modulo a prime above $2$ using the grading defined
by the sign object proves Theorem~B in the factorizable case. The general
case follows by de-equivariantizing by the M\"uger center
and lifting a simple projective object back to $\C$.

The difficulty in proving Theorem~C is that passage to the
pivotalization multiplies the Frobenius--Perron dimension of
the center by $4$, whereas $\FPdim W$ may be even. We show
that the same factor of $4$ occurs in the codegree of a
simple projective lift $V$ of $W$, i.e., $f_V/4$ is an
algebraic integer. This allows us to apply
Proposition~\ref{prop:arithmetic}.

Having established pivotality in prime dimension, in
Section~\ref{sec:main-proof} we apply
Proposition~\ref{prop:arithmetic} directly to $\Zc(\C)$.
We show that in a counterexample to Theorem~A the
Frobenius--Perron object $Q_0$ would be the only simple
projective object of the center up to isomorphism.
Writing $d_0=\FPdim Q_0$, we obtain the multiplicity formula
\[
[Q_0\otimes Q_0:Q_0]=\frac{d_0^3}{p^2},
\]
which is impossible since $0<d_0<p$. 

\subsection{AI use declaration}
In discussions with the authors, Claude (Anthropic) developed
the original proof of Theorem~A. In particular, Claude extended
the construction of the distinguished simple object in the
proof of \cite[Proposition~8.22]{ENO05} to the nonsemisimple
setting, generalized the notion of formal codegree, and
established the codegree identity in the ribbon case and its
arithmetic consequences. The authors suggested the reduction
to integral categories and worked it out with Claude's
assistance.

The present paper substantially revises a
\href{https://hexagonmath.org/2612.00835v2}{preliminary version on Hexagon},
written largely by AI. ChatGPT (OpenAI) proved the pivotal
version of the codegree identity proposed in Remark~4.2 of
that version. Discussions with ChatGPT led to the pivotality
argument and the more general results of
Section~\ref{sec:pivotality}, as well as substantial
simplifications of the proofs. ChatGPT also assisted with
literature searches, checking references, and reorganizing,
drafting, and editing the manuscript.

The authors verified all mathematical arguments, reviewed
and edited the entire manuscript, and made the final decisions
concerning its mathematical content and exposition. They take
full responsibility for the paper.

\subsection{Acknowledgments} We are delighted to dedicate this paper to Dave Benson, a great inspiration to us, on the occasion of his 70th birthday. The work of P.E. was supported by
the NSF grants DMS-2001318 and DMS-2502467. The work of
D.N.\ was supported by the National Science Foundation
under Grant No.\ DMS-2302267.

\section{Integrality and prime-dimensional preliminaries}\label{sec:integral}

Let $\D$ be a finite tensor category and let $\Irr(\D)$ denote
the set of isomorphism classes of its simple objects. For $U\in\Irr(\D)$,
let $P_U$ be its projective cover and set $d_U=\FPdim U$,
$p_U=\FPdim P_U$. The \emph{Cartan matrix} $C=(C_{UW})$ has entries
$C_{UW}=[P_U:W]$, the composition multiplicities of $W$ in $P_U$.
Recall that (see \cite[Section~2.7]{EO})
\[
\FPdim\D
=\sum_{U\in\Irr(\D)}d_Up_U
=\sum_{U,W\in\Irr(\D)}C_{UW}d_Ud_W.
\]

A \emph{grading} of $\D$ by a finite group $G$ is a direct sum
decomposition $\D=\bigoplus_{g\in G}\D_g$ as an abelian
category such that $\D_g\otimes\D_h\subseteq\D_{gh}$.
It is \emph{faithful} if $\D_g\ne0$ for all $g\in G$.
Equivalently, a grading of $\D$ is a grading of its
Grothendieck ring in which the simple classes are homogeneous
and $\deg U=\deg W$ whenever $C_{UW}\ne0$.

For a faithful $G$-grading of $\D$ we have
\begin{equation}\label{eq:grading-dimension}
\FPdim\D_g:=\sum_{U\in\Irr(\D_g)}d_Up_U
=\frac{\FPdim\D}{|G|}
\end{equation}
for all $g\in G$ (cf.\ \cite[Proposition~8.20]{ENO05}).
Indeed, as $P_U$ has the same degree as $U$, the identity
$[X]R=d_XR$ for the \emph{regular element} $R=\sum_gR_g$,
where $R_g=\sum_{U\in\Irr(\D_g)}d_U[P_U]$, yields
$[X]R_g=d_XR_{hg}$ for $X\in\Irr(\D_h)$. Thus
$\FPdim R_g$ is independent of $g$.

Suppose now that $\FPdim\D\in \mathbb{Z}$. Recall that
$d_U$ is an algebraic integer and $|\sigma(d_U)|\leq d_U$
for every $\sigma\in\Gal(\overline{\mathbb Q}/\mathbb Q)$
(see \cite[Proposition~3.3.4]{EGNO}). Thus
\[
\FPdim\D
=\left|\sum_{U,W}C_{UW}\sigma(d_Ud_W)\right|
\leq\sum_{U,W}C_{UW}|\sigma(d_Ud_W)|
\leq\sum_{U,W}C_{UW}d_Ud_W=\FPdim\D.
\]
Equality throughout implies that $d_Ud_W$ is invariant
under Galois conjugation whenever $C_{UW}\ne0$,
and hence is an integer. In particular,
$d_U^2,d_Up_U\in\mathbb Z$
(cf.\ \cite[Proposition~8.27]{ENO05}).
Consequently, if $\D$ is faithfully $G$-graded, then
$|G|$ divides $\FPdim\D$ by \eqref{eq:grading-dimension}.

\begin{proposition}[{cf.\ \cite[Corollary~3.11]{GN}}]\label{prop:integrality}
If $\FPdim\D$ is odd or equals $2$,
then $\D$ is integral.
\end{proposition}

\begin{proof}
If $\D$ is not integral, there exists
$\sigma\in\Gal(\overline{\mathbb Q}/\mathbb Q)$ for which the function
\[
\varepsilon\colon\Irr(\D)\to\{\pm1\},\qquad
U\mapsto\frac{\sigma(d_U)}{d_U},
\]
is not identically $1$. By the above, $\varepsilon(U)=\varepsilon(W)$
whenever $C_{UW}\ne0$. Applying $\sigma$ to the identity
$d_Ud_V=\sum_W[U\otimes V:W]d_W$ and using positivity,
we see that $\varepsilon(W)=\varepsilon(U)\varepsilon(V)$
whenever $[U\otimes V:W]\ne0$. Thus $\varepsilon$ defines
a faithful $\mathbb Z/2$-grading $\D=\D_+\oplus\D_-$.
Hence $\FPdim\D$ is even, and for any $U\in\Irr(\D_-)$
we have $\FPdim\D/2\geq d_Up_U\geq d_U^2\geq2$, since
$d_U$ is not an integer. Thus $\FPdim\D\ne2$.
\end{proof}

For an arbitrary finite tensor category $\D$, the group
$\Aut_\otimes(\Id_\D)$ is finite abelian, since it embeds
into the group of invertible objects of $\Zc(\D)$
via $\xi\mapsto(\one,\xi)$. Hence its elements
have finite order and act by scalars on indecomposable
objects. They can thus be identified with functions
$\xi:\Irr(\D)\to \Bbbk^\times$ satisfying
\begin{equation}\label{eq:tensor-automorphisms}
\xi(U)=\xi(W)\quad\text{if }C_{UW}\ne0,\qquad
\xi(W)=\xi(U)\xi(V)\quad\text{if }[U\otimes V:W]\ne0.
\end{equation}
Conversely, the first condition defines a scalar action on each
block and the second ensures monoidality by exactness of tensor
products (cf.\ \cite[Proposition~4.14.3]{EGNO} for the semisimple case).

Thus $\D$ is graded by the character group of
$\operatorname{Aut}_{\otimes}(\mathrm{Id}_{\D})$, with
$(\deg U)(\xi)=\xi(U)$ for $U\in\Irr(\D)$.
This grading is faithful since the degrees that occur form
a subgroup and separate points.

\begin{corollary}\label{cor:prime-dimension}
Let $\C$ be a finite tensor category of prime
Frobenius--Perron dimension $p$. Then $\C$ is integral.
Moreover, either $\C$ is pointed and semisimple, or $p$ is
odd, $\C$ has no nontrivial invertible objects (in particular,
it is unimodular), and $\Aut_\otimes(\Id_\C)=1$.
\end{corollary}

\begin{proof}
Integrality follows from Proposition~\ref{prop:integrality}.
If $\C$ is semisimple, it is pointed by
\cite[Corollary~8.30]{ENO05}. Suppose that $\C$ is not
semisimple. Then $p$ is odd, since for $p=2$ the dimension
formula would force $P_\one$ to be a nonsplit self-extension
of $\one$, contrary to \cite[Theorem~2.17]{EO}.

By integrality and \cite[Theorem~7.17.6 and Proposition~6.3.3]{EGNO},
the only proper tensor subcategory of $\C$ is $\Vec$.
Thus $\C$ has no nontrivial invertible objects and is therefore
unimodular. Moreover, the neutral component of any grading
contains $P_\one$ and hence coincides with $\C$.
It follows that $\Aut_\otimes(\Id_\C)=1$.
\end{proof}


\section{Simple projectives and central characters}\label{sec:chars}

In this section and the next one, let $\D$ be a factorizable
pivotal finite tensor category over $\Bbbk$.
Shimizu \cite[Theorem~1.1]{S19} proved that factorizability
in the sense of \cite[Definition~4.2]{ENO04} is equivalent
to triviality of the M\"uger center.
We fix an
embedding $\overline{\mathbb Q}\hookrightarrow\Bbbk$, where
$\overline{\mathbb Q}\subseteq\mathbb C$ is the field of
algebraic numbers. Set
$N=\FPdim\D$ and $A=\Gr(\D)\otimes_{\mathbb Z}\Bbbk$.
Let $\Pi\subseteq\Irr(\D)$ be the set of isomorphism classes
of simple projective objects. By \cite[Theorem~1.2]{GR},
$\Pi$ is nonempty.  Let
\[
J=\operatorname{span}_{\Bbbk}
\{[P_U]:U\in\Irr(\D)\}\subseteq A
\]
be the ideal spanned by the classes of projective objects.

By \cite[Corollary~2.12]{GR}, there is an injective
algebra homomorphism
\[
\rho\colon A\longrightarrow\End(\Id_\D)
\]
given by
\begin{equation}\label{eq:rho}
\rho([X])_Y=
\operatorname{ptr}^{\,l}_X(c_{Y,X}c_{X,Y}),
\end{equation}
where $\operatorname{ptr}^{\,l}_X$ denotes the left
partial pivotal trace over $X$.
We apply this result to $\D^{\mathrm{rev}}$,
the category with reverse braiding, since
\cite[(2.11)]{GR} uses the inverse monodromy.
By a character of $A$ we mean a unital algebra homomorphism
$A\to\Bbbk$. For $V\in\Pi$, let $\omega_V\colon A\to\Bbbk$
be the \emph{central character} of $V$ defined by
\[
\rho(x)_V=\omega_V(x)\id_V,\qquad x\in A,
\]
and let $e_V$ be the primitive idempotent
of $\End(\Id_\D)$ corresponding to the semisimple
block containing $V$.

It follows from \cite[(2.25), Proposition~7.1 and Theorem~8.4]{GR},
applied to
$\D^{\mathrm{rev}}$, that $\rho(J)$ is spanned by
the natural endomorphisms $\phi_{P_U}$,
$U\in\Irr(\D)$, constructed in that paper.
By \cite[Proposition~7.4]{GR}, the products
$\phi_{P_U}\phi_{P_W}$ vanish unless $U=W\in\Pi$,
in which case they are nonzero scalar multiples of $e_U$.
Hence
\begin{equation}\label{eq:projective-ideal-square}
\rho(J^2)=\bigoplus_{V\in\Pi}\Bbbk e_V.
\end{equation}
Thus the elements $q_V:=\rho^{-1}(e_V)$, $V\in\Pi$,
form a basis of pairwise orthogonal idempotents of $J^2$,
and
\begin{equation}
\label{eq:projective-eigenvectors}
xq_V=\omega_V(x)q_V,\qquad x\in A.
\end{equation}
In particular, the characters $\omega_V$, $V\in\Pi$,
are pairwise distinct.
Indeed, evaluating $\rho(q_V)=e_V$ on $W\in\Pi$ gives
$\omega_W(q_V)=\delta_{W,V}$.

Denote by $*$ the $\Bbbk$-linear involution of $A$ induced by duality.

For a character $\chi$ of $A$, write $\chi(U)=\chi([U])$ and set
\[
E_\chi=\sum_{U\in\Irr(\D)}\chi(U^*)[P_U]\in J.
\]
We define the \emph{codegree} of $\chi$ by
\begin{equation}\label{eq:codegree}
f_\chi:=\chi(E_\chi)=
\sum_{U,W\in\Irr(\D)}C_{UW}\chi(U^*)\chi(W).
\end{equation}
In the semisimple case this is the usual formal codegree
\cite[Example~2.4]{O}.

\begin{lemma}\label{lem:character-eigenvector}
For every character $\chi$ of $A$ we have
\[
x E_\chi=\chi(x)E_\chi,\qquad x\in A.
\]
The coefficient of $[W]$ in $E_\chi$ is $\chi(P_{W^*})$
for every $W\in\Irr(\D)$.
\end{lemma}

\begin{proof}
By rigidity and pivotality, the multiplicity of $P_W$ as a
direct summand of $X\otimes P_U$ is $[X^*\otimes W:U]$. Hence
\[
[X]E_\chi
=\sum_{U,W}[X^*\otimes W:U]\chi(U^*)[P_W]
=\sum_W\chi\big((X^*\otimes W)^*\big)[P_W]
=\chi(X)E_\chi.
\]
Since $\D$ is factorizable, it is unimodular
\cite[Proposition~8.10.10]{EGNO}. Hence $P_U^*\cong P_{U^*}$
by pivotality (see also \cite[proof of Theorem~8.4]{GR}). Thus
\[
C_{UW}=\dim\Hom(P_W,P_U)
=\dim\Hom(P_{U^*},P_{W^*})=C_{W^*U^*}.
\]
It follows that $\sum_U C_{UW}\chi(U^*)=\chi(P_{W^*})$.
\end{proof}

For distinct characters $\chi,\psi$ of $A$, Lemma~\ref{lem:character-eigenvector}
gives the orthogonality relation
\begin{equation}\label{eq:orthogonality}
\chi(E_\psi)=0.
\end{equation}
Indeed, applying $\chi$ to $xE_\psi=\psi(x)E_\psi$ gives
$(\chi(x)-\psi(x))\chi(E_\psi)=0$ for all $x\in A$.

\begin{proposition}\label{prop:nonzero-codegree}
For a character $\chi$ of $A$, the following conditions
are equivalent:
\begin{enumerate}[label=\textup{(\roman*)}]
\item $f_\chi\ne0$;
\item $\chi(J)\ne0$;
\item $\chi=\omega_V$ for some $V\in\Pi$.
\end{enumerate}
Moreover, the object $V$ in {\rm(iii)} is unique up to
isomorphism, and
\begin{equation}\label{eq:codegree-idempotent}
\rho(E_{\omega_V})=f_{\omega_V}e_V.
\end{equation}
\end{proposition}

\begin{proof}
Since $E_\chi\in J$, (i) implies (ii).

Suppose (ii) holds. Then $\chi(J^2)\ne0$, so by
\eqref{eq:projective-ideal-square} there exists
$V\in\Pi$ such that $\chi(q_V)=1$. Applying $\chi$
to the identity $xq_V=\omega_V(x)q_V$ we obtain (iii).

Finally, suppose $\chi=\omega_V$.

Since $\chi(q_V)=1$, Lemma~\ref{lem:character-eigenvector}
and \eqref{eq:projective-eigenvectors} give
\[
E_\chi=q_V E_\chi=\chi(E_\chi)q_V=f_\chi q_V,
\]
which proves \eqref{eq:codegree-idempotent}.
Moreover, $\chi(J)\ne0$ since $q_V\in J$. Thus
$\chi(P_{W^*})\ne0$ for some $W$, so $E_\chi\ne0$ by the same lemma.
Hence $f_\chi\ne0$, proving (i).

The uniqueness of $V$ follows from the fact that
the characters $\omega_V$, $V\in\Pi$, are pairwise
distinct.
\end{proof}

For the Frobenius--Perron character $\FP$ of $A$,
we have
\[
E_\FP=R=\sum_{U\in\Irr(\D)}d_U[P_U],
\qquad
f_\FP=\sum_{U\in\Irr(\D)}d_Up_U=N.
\]
Thus by Proposition~\ref{prop:nonzero-codegree} there
exists a unique (up to isomorphism) simple projective
object $Q_0$ such that
\begin{equation}\label{eq:distinguished-projective}
\omega_{Q_0}=\FP.
\end{equation}

We call $Q_0$ the \emph{Frobenius--Perron object} of $\D$.
Set $d_0=\FPdim Q_0$ and $f_V=f_{\omega_V}$
for $V\in\Pi$.

In the semisimple ribbon case, this recovers the
construction of the distinguished simple object in the
proof of \cite[Proposition~8.22]{ENO05}, where the identity
\eqref{eq:dimension-identity} below was used, with
$\D=\Zc(\C)$, to establish the algebraic integrality
of $\dim(\C)/\FPdim\C$.

The Frobenius--Perron object $Q_0$ may be viewed as a
categorical analogue of the Steinberg module. Indeed, let $\mathfrak g$ be a
simple Lie algebra and let $q$ be a root of unity of odd
order $\ell>1$ relatively prime to the determinant of the
Cartan matrix of $\mathfrak g$, with $3\nmid\ell$ in
type $G_2$. Then the pivotal category $\Rep(u_q(\mathfrak g))$
is factorizable \cite[Example~6.6]{S19}, and its
unique simple projective object is the Steinberg
module \cite[Section~2]{Ku}.

\section{A codegree identity and its arithmetic consequences}
\label{sec:identity}

Since both pivotal traces vanish on projective objects
in the nonsemisimple case, we will use instead
a \emph{modified right trace} \cite{GKP},
i.e., a family of
linear functions
\[
t_P\colon\End(P)\longrightarrow\Bbbk
\]
satisfying
\[
t_Q(fg)=t_P(gf),\qquad
t_{P\otimes X}(h)=t_P(\operatorname{ptr}^{\,r}_X(h)),
\]
where $P,Q$ are projective, $f\colon P\to Q$,
$g\colon Q\to P$, $X\in\D$ and
$h\in\End(P\otimes X)$, and $\operatorname{ptr}^{\,r}_X$
denotes the right partial pivotal trace over $X$.

By \cite[Proposition~4.2]{GR}, there exists a nonzero
modified trace, unique up to scalar, and every such
trace is nondegenerate.
Here nondegeneracy means that the pairing
\[
\Hom(P,Q)\times\Hom(Q,P)\longrightarrow\Bbbk,
\qquad (f,g)\longmapsto t_Q(fg),
\]
is nondegenerate for all projective objects $P,Q$.

Fix a nonzero modified trace $t$.

\begin{lemma}\label{lem:trace-symmetry}
There is a bilinear form $B$ on $J$ given on projective objects
$P,P'$ by
\[
B([P],[P'])=t_{P'}\bigl(\rho([P])_{P'}\bigr).
\]
It satisfies
\begin{equation}\label{eq:trace-symmetry}
B(x,y)=B(y^*,x^*),\qquad x,y\in J.
\end{equation}
\end{lemma}

\begin{proof}
By \cite[Lemma~4.5]{GR} applied to $\D^{\mathrm{rev}}$
with both endomorphisms equal to the identity, we have
\[
t_{P'}\bigl(\rho([P])_{P'}\bigr)
=t_{P^*}\bigl(\rho([(P')^*])_{P^*}\bigr)
\]
(see the equality preceding \cite[(8.24)]{GR}).
The left hand side depends linearly on $[P]$ and the right
hand side depends linearly on $[P']$. Thus the pairing
descends to $J\times J$ and satisfies \eqref{eq:trace-symmetry}.
\end{proof}

\begin{proposition}\label{prop:codegree-identity}
For every $V\in\Pi$ we have
\begin{equation}\label{eq:identity}
\frac{f_V}{N}
=\frac{\omega_V(Q_0)\omega_V(Q_0^*)}{d_V^2}.
\end{equation}
\end{proposition}

\begin{proof}
For $V\in\Pi$, let $m_V=t_V(\id_V)$ be its
\emph{modified dimension}. By nondegeneracy of the
modified trace, $m_V\ne0$.
By the definition of $B$, for every $V\in\Pi$ we have
\[
B(x,[V])=m_V\omega_V(x),\qquad x\in J.
\]
Put $\chi=\omega_V$. Applying \eqref{eq:trace-symmetry} to
$[Q_0^*]$ and $[V]$ and using \eqref{eq:distinguished-projective},
we obtain
\begin{equation}\label{eq:short-trace}
m_V\chi(Q_0^*)=B([Q_0^*],[V])=B([V^*],[Q_0])=m_{Q_0}d_V.
\end{equation}

Since each simple projective forms a block by itself,
\eqref{eq:codegree-idempotent} implies that
\[
B(E_{\omega_V},[P_U])=\delta_{U,V}f_Vm_V,
\qquad U\in\Irr(\D).
\]
Moreover, since $P_U^*\cong P_{U^*}$, we have
\[
E_\chi^*=\sum_{U\in\Irr(\D)}\chi(U)[P_U],\qquad
E_\FP^*=E_\FP.
\]
Thus, applying \eqref{eq:trace-symmetry} to $E_\chi$ and $E_\FP$,
we obtain
\begin{equation}\label{eq:regular-trace}
f_V d_V m_V=B(E_\chi,E_\FP)
=B(E_\FP,E_\chi^*)=N\chi(Q_0)m_{Q_0}.
\end{equation}
Eliminating $m_{Q_0}/m_V$ from
\eqref{eq:short-trace} and \eqref{eq:regular-trace}
gives \eqref{eq:identity}.
\end{proof}

Let $j:\Id_\D\to(-)^{**}$ be the pivotal structure
and $u:\Id_\D\to(-)^{**}$ the Drinfeld isomorphism.
Set $\theta=u^{-1}j$. For a simple object $X$,
we also denote by $\theta_X$ the scalar by which it acts.
Dualizing \eqref{eq:rho} and moving the partial trace
from right to left using the braiding, we obtain
\[
(\rho([X^*])_V)^*
=\frac{\theta_X}{\theta_{X^*}}\rho([X])_{V^*},
\qquad V\in\Pi.
\]
In particular,
$\omega_{Q_0^*}(X)=(\theta_{X^*}/\theta_X)d_X$.
The ratio of $\theta$ and its dual is a tensor automorphism
of the identity functor and hence is determined by its
values on simple objects. Thus, by
Proposition~\ref{prop:nonzero-codegree},
the Frobenius--Perron object $Q_0$ is self-dual
if and only if the pivotal structure of $\D$ is ribbon. In this case \eqref{eq:identity} becomes
\[
\frac{f_V}{N}=\left(\frac{\omega_V(Q_0)}{d_V}\right)^2,
\]
and, normalizing the modified trace by $m_{Q_0}=1$,
we obtain from \eqref{eq:short-trace} and
\eqref{eq:identity}
\[
f_V=\frac{N}{m_V^2},\qquad
\omega_V(Q_0)=\frac{d_V}{m_V}.
\]

In the semisimple ribbon case, with this normalization,
$m_V=\dim(V)/\dim(Q_0)$. On the other hand, by
orthogonality of the $S$-matrix,
$f_V=\dim(\D)/\dim(V)^2$. Thus \eqref{eq:identity}
is equivalent to the identity
\begin{equation}\label{eq:dimension-identity}
\dim(Q_0)^2=\frac{\dim(\D)}{\FPdim\D},
\end{equation}
from the proof of \cite[Proposition~8.22]{ENO05}.
In particular, if $\D$
is pseudo-unitary with its canonical spherical structure,
then $Q_0=\one$, and \eqref{eq:identity} reduces to
$f_V=N/d_V^2$.

The following lemma holds for arbitrary finite tensor
categories over $\Bbbk$, with the same notation as above,
where $U^*$ denotes the left dual of $U$.
We regard character values as complex algebraic numbers
via the embedding fixed in Section~\ref{sec:chars}.

\begin{lemma}\label{lem:codegree-bound}
For every character $\chi$ of $A$ and every object
$X\in\D$, the numbers $\chi(X)$ and $f_\chi$ are
algebraic integers and
\[
|\chi(X)|\leq\FPdim X,\qquad |f_\chi|\leq N.
\]
Moreover, $|f_\chi|=N$ if and only if there exists
$\xi\in\Aut_\otimes(\Id_\D)$ such that
$\chi(U)=\xi(U)d_U$ for all $U\in\Irr(\D)$.
In this case $f_\chi=N$.
\end{lemma}

\begin{proof}
The number $\chi(X)$ is an eigenvalue of the integral
matrix of left multiplication by $[X]$, whose spectral
radius is $\FPdim X$. By \eqref{eq:codegree}, $f_\chi$ is
an algebraic integer and
\[
|f_\chi|
\leq\sum_{U,W}C_{UW}|\chi(U^*)\chi(W)|
\leq\sum_{U,W}C_{UW}d_Ud_W=N.
\]

Suppose that $|f_\chi|=N$. Since the summand
corresponding to $U=W=\one$ is positive, equality
in the above inequalities implies that
\[
\chi(U^*)\chi(W)=d_Ud_W
\quad\text{whenever }C_{UW}\ne0.
\]
In particular, since $C_{UU}\ne0$, we have
$|\chi(U)|=d_U$. Set $\xi(U)=\chi(U)/d_U$.
Then $\xi(U^*)=\xi(U)^{-1}$ and
$\xi(U)=\xi(W)$ whenever $C_{UW}\ne0$.

By multiplicativity of $\chi$, we have
\[
\xi(U)\xi(V)=
\sum_W\frac{[U\otimes V:W]d_W}{d_Ud_V}\xi(W).
\]
Since the right hand side is a convex combination
of complex numbers of absolute value $1$, we obtain
$\xi(W)=\xi(U)\xi(V)$ whenever $[U\otimes V:W]\ne0$.
Thus $\xi$ defines a tensor automorphism of $\Id_\D$
by \eqref{eq:tensor-automorphisms}.

Conversely, suppose that $\chi(U)=\xi(U) d_U$ for all
$U\in\Irr(\D)$, where $\xi\in\Aut_\otimes(\Id_\D)$.
Then $\chi(U^*)\chi(W)=d_Ud_W$ whenever $C_{UW}\ne0$,
so $f_\chi=N$.
\end{proof}

Returning to the factorizable pivotal setting, we assume
for the rest of this section that $\D$ is integral.

\begin{proposition}\label{prop:arithmetic}
Let $V\in\Pi$ and suppose that there exists a positive
divisor $c$ of $N$ such that $f_V/c$ is an algebraic
integer and $\gcd(d_V,N/c)=1$.
Then $f_V=N$, $d_V=d_0$, and there exists
$\xi\in\Aut_\otimes(\Id_\D)$ such that
\[
\omega_V(U)=\xi(U)d_U,\qquad U\in\Irr(\D).
\]
\end{proposition}

\begin{proof}
By \eqref{eq:identity}, we have
\[
\frac{f_V}{N}
=\frac{f_V/c}{N/c}
=\frac{\omega_V(Q_0)\omega_V(Q_0^*)}{d_V^2}.
\]
Since $f_V/c$ and $\omega_V(Q_0)\omega_V(Q_0^*)$ are algebraic
integers and $N/c$ and $d_V^2$ are relatively prime,
B\'ezout's identity implies that
$f_V/N$ is an algebraic integer.

For $\sigma\in\Gal(\overline{\mathbb Q}/\mathbb Q)$,
let $\sigma\omega_V$ be the character defined by
$(\sigma\omega_V)(U)=\sigma(\omega_V(U))$ for
$U\in\Irr(\D)$.
By Lemma~\ref{lem:codegree-bound}, we have
\[
|\sigma(f_V)|=|f_{\sigma\omega_V}|\leq N
\]
for every such $\sigma$.
Thus $f_V/N$ is a nonzero algebraic integer all of whose
Galois conjugates have absolute value at most $1$.
Taking norms, we obtain $|f_V|=N$.
Hence by Lemma~\ref{lem:codegree-bound}, $f_V=N$ and
$\omega_V(U)=\xi(U)d_U$ for some
$\xi\in\Aut_\otimes(\Id_\D)$.

Since $\xi(Q_0)\xi(Q_0^*)=1$,
\eqref{eq:identity} gives
\[
d_V^2=\omega_V(Q_0)\omega_V(Q_0^*)=d_0^2.
\]
Thus $d_V=d_0$.
\end{proof}

In the semisimple case, $\D$ is pseudo-unitary
\cite[Proposition~8.24]{ENO05}, so $f_V=N/d_V^2$.
Indeed, replacing the pivotal structure by the
canonical spherical structure multiplies $\omega_V(U)$ by
$\xi(U)$ for some $\xi\in\Aut_\otimes(\Id_\D)$, which
leaves $f_V$ unchanged by
\eqref{eq:tensor-automorphisms} and \eqref{eq:codegree}. Thus the
algebraic integrality of $f_V$ implies that $d_V^2$ divides $N$
\cite[Lemma~1.2]{EG}.
In particular, if $d_V$ is relatively prime to $N$,
then $V$ is invertible. Proposition~\ref{prop:arithmetic}
may be viewed as a nonsemisimple analogue of this
observation.

\section{Pivotality}\label{sec:pivotality}

We first recall the pivotalization of a unimodular finite
tensor category $\C$. Put $T=(-)^{**}$ and let
$\gamma\colon\Id_\C\xrightarrow{\sim}T^2$ be its Radford
isomorphism \cite[Theorem~3.3]{ENO04}.
Compatibility of tensor natural isomorphisms with duality
gives $\gamma_{X^*}=(\gamma_X^*)^{-1}$ and hence
$\gamma_{TX}=T(\gamma_X)$, with the canonical duality
identifications understood. Thus $T$ and $\gamma$ define
an action of $\mathbb Z/2$ on $\C$.
Its equivariantization $\tC=\C^{\mathbb Z/2}$ is the
\emph{pivotalization} of $\C$
(cf.\ \cite[Remark~3.1]{ENO05} and \cite[Section~7.21]{EGNO}).
Its objects are pairs $(X,u)$ with
$u\colon X\xrightarrow{\sim}TX$ satisfying $T(u)u=\gamma_X$,
and its pivotal structure is $j_{(X,u)}=u$.
The forgetful functor $F\colon\tC\to\C$ has a common exact
left and right adjoint $\Ind$, with
$F\Ind(X)\cong X\oplus TX$.
In particular, $F$ preserves projectives and
$\FPdim\tC=2\FPdim\C$ (since $\Ind$ takes the regular
element of $\C$ to that of $\tC$).

The sign object $\sgn=(\one,-\id_\one)$ of $\tC$ has pivotal
dimension $-1$, and tensoring with it replaces $u$ by $-u$.

\begin{lemma}\label{lem:monodromy}
For any factorizable finite tensor category $\D$,
monodromy gives an isomorphism
\[
\operatorname{Inv}(\D)\cong\Aut_\otimes(\Id_\D).
\]
\end{lemma}

\begin{proof}
The canonical equivalence
$\D\boxtimes\D^{\mathrm{rev}}\simeq\Zc(\D)$ identifies
the objects $a\boxtimes a^*$, $a\in\operatorname{Inv}(\D)$,
with the central lifts of $\one$. Such lifts are precisely
the tensor automorphisms of $\Id_\D$, and the half-braiding
corresponding to $a$ is given by monodromy with $a$
(cf.\ \cite[Lemma~8.22.9]{EGNO}).
For Drinfeld centers, this is also a special case of
\cite[Theorem~5.3]{S23}.
\end{proof}

Set $\D=\Zc(\tC)$ and use the notation of Section~\ref{sec:chars} for
$\D$.
The sign object $\sgn$ has a central lift $s$
whose half-braiding is the identity (after applying $F$
and the unit constraints). Thus $s^2\cong\one$,
$c_{s,s}=\id$, and $\dim(s)=-1$ with respect to the induced pivotal structure on $\D$.

Let $\eta$ be the nontrivial involution corresponding to
$s$ under the isomorphism of Lemma~\ref{lem:monodromy},
and write $\D=\D_+\oplus\D_-$ for the corresponding faithful grading.
Then $\D_+$ is the centralizer of $s$, and
\begin{equation}\label{eq:sign-character}
\eta(s)=1,\qquad \omega_V(s)=-\eta(V)\quad(V\in\Pi).
\end{equation}
The second identity follows from \eqref{eq:rho},
since taking the partial pivotal trace of the
monodromy over $s$ gives $\dim(s)\eta(V)=-\eta(V)$.

Since $\eta(s)=1$, tensoring with $s$ preserves both
components of the grading.
If $\FPdim\C=n$, then $\FPdim\D_\pm=2n^2$
by \eqref{eq:grading-dimension}.

\begin{lemma}\label{lem:centralizer-pivotalization}
There is a braided equivalence
\begin{equation}\label{eq:centralizer-equivariantization}
\D_+\simeq \Zc(\C)^{\mathbb Z/2},
\end{equation}
where the action on $\Zc(\C)$ is induced by $T$ and $\gamma$.
Under this equivalence, forgetting equivariance preserves
simple and projective objects.
Conversely, every simple projective object of $\Zc(\C)$
admits a simple projective lift to $\D_+$ with the same
Frobenius--Perron dimension.
Tensoring with $s$ acts freely on $\Irr(\D_+)$.
\end{lemma}

\begin{proof}
For $((X,\sigma),u)\in\Zc(\C)^{\mathbb Z/2}$,
equivariance makes $\sigma_{F(Y)}$, $Y\in\tC$,
a half-braiding on $(X,u)$ in $\tC$.
Since $F(\sgn)=\one$, this gives a braided tensor
functor $\Zc(\C)^{\mathbb Z/2}\to\D_+$ sending
the sign representation to $s$.
It is fully faithful since every $X\in\C$ is a direct
summand of $F\Ind(X)$. As both categories have
Frobenius--Perron dimension $2n^2$,
\eqref{eq:centralizer-equivariantization} follows
from \cite[Proposition~6.3.3]{EGNO}.

The functor $T$ induced on $\Zc(\C)$ is canonically isomorphic to the
double dual functor. For a simple object $W$ of $\Zc(\C)$, the Drinfeld
isomorphism gives $v\colon W\xrightarrow{\sim}TW$.
Since $\End(W)=\Bbbk$, the map
$\gamma_W^{-1}T(v)v$ is a nonzero scalar. Rescaling $v$,
we obtain $T(v)v=\gamma_W$.
The two equivariant lifts $(W,v)$ and $(W,-v)$
are simple and their direct sum is the induced object
of $W$. They are interchanged by tensoring with $s$ and
are nonisomorphic since every endomorphism of $W$ is a scalar.

Now let $Y$ be a simple object in $\Zc(\C)^{\mathbb Z/2}$ and let $W$
be a simple subobject of its underlying object.
By adjunction, there is a nonzero morphism from the
induced object of $W$ to $Y$. Hence $Y$ is isomorphic
to one of the two lifts of $W$. Thus forgetting
equivariance preserves simplicity.

Forgetting equivariance preserves projectives, since
its right adjoint is exact. Conversely, an equivariant
lift of a projective object is projective by exactness
of taking $\mathbb Z/2$-invariants.

Frobenius--Perron dimensions are preserved since
forgetting equivariance is a tensor functor.
\end{proof}

\begin{theorem}[\textbf{= Theorem~B}]\label{thm:braided-projective}
Every braided finite tensor category $\C$ whose Frobenius--Perron
dimension has odd norm contains a simple projective object.
\end{theorem}

\begin{proof}
First suppose that $\C$ is factorizable, hence unimodular.
Put $n=\FPdim\C$ and form $\tC$ and $\D=\Zc(\tC)$ as above.
Since $\D$ is factorizable and pivotal, the results of
Section~\ref{sec:chars} apply.

By Lemma~\ref{lem:centralizer-pivotalization}, tensoring
with $s$ partitions $\Irr(\D_+)$ into pairs. Let $S$ contain
one representative of each pair. Since
$P_{s\otimes L}\cong s\otimes P_L$, we have
\[
\sum_{L\in S}d_Lp_L=\frac{\FPdim\D_+}{2}=n^2.
\]
Fix a prime $\mathfrak p$ above $2$ in the ring of integers of
a number field containing $n$ and all $d_L,p_L$. Since $n$ has
odd norm, $n\notin\mathfrak p$. Thus $p_L\notin\mathfrak p$
for some $L\in S$.
Put $P=P_L$. Then $P\in\D_+$.

We have
\[
(1-[s])[P]^2\ne0\qquad\text{in }J^2.
\]
Indeed, $[P]^2$ is supported in $\D_+$ and has Frobenius--Perron
dimension $p_L^2\notin\mathfrak p$. But an $s$-invariant class
in $\Gr(\D_+)$ is an integral linear combination of
$[U]+[s\otimes U]$, $U\in S$, each of Frobenius--Perron dimension
$2d_U\in\mathfrak p$.

By \eqref{eq:projective-eigenvectors} and \eqref{eq:sign-character},
for every $V\in\Pi$ we have
\[
(1-[s])q_V=(1+\eta(V))q_V=
\begin{cases}
2q_V,& V\in\D_+,\\
0,& V\in\D_-.
\end{cases}
\]
Since the $q_V$, $V\in\Pi$, form a basis of $J^2$, it follows
that $\D_+$ contains a simple projective object.
Lemma~\ref{lem:centralizer-pivotalization}
then gives a simple projective object in
$\Zc(\C)\simeq\C\boxtimes\C^{\mathrm{rev}}$ and hence in $\C$.

In general, the M\"uger center of $\C$ has integer
Frobenius--Perron dimension $m$ by \cite[Exercise~9.11.13]{EGNO},
and $n/m$ is an algebraic integer by \cite[Theorem~7.17.6]{EGNO},
where $n=\FPdim\C$. Since $n$ has odd norm, $m$ is odd.
Thus the M\"uger center is Tannakian, say $\Rep(G)$,
by \cite[Exercise~9.11.13]{EGNO}.
Let $\Ec$ be the de-equivariantization of $\C$ by
$\Rep(G)$. By \cite[Section~4.3 and Theorem~7.5]{NP},
$\C\simeq\Ec^G$ and $\Ec$ is factorizable.
Moreover, $\FPdim\Ec=n/|G|=n/m$ has odd norm.
By the case just proved, $\Ec$ contains a
simple projective object $X$. 
Let $V$ be a simple quotient in $\Ec^G$ of the object
induced from $X$.  The underlying object of $V$ is a direct
summand of the semisimple object $\bigoplus_{g\in G}gX$,
hence is projective. Thus $V$ is projective by exactness of
taking $G$-invariants.
\end{proof}

Since $\FPdim\Zc(\C)=(\FPdim\C)^2$, the assertion about
Drinfeld centers in Theorem~B follows as well.

\begin{remark*}
The proof only requires that $n$ lie outside \emph{some} prime
above $2$ in the ring of integers of $\mathbb Q(n)$. Indeed,
we may take $\mathfrak p$ above that prime, and the same condition
passes to $n/m$ since $m$ is an integer.
\end{remark*}

\begin{corollary}\label{cor:odd-chevalley}
Let $\C$ be a braided finite tensor category whose
Frobenius--Perron dimension has odd norm. Then $\C$ has the Chevalley
property if and only if it is semisimple.
\end{corollary}

\begin{proof}
Suppose that $\C$ has the Chevalley property.
By Theorem~\ref{thm:braided-projective}, $\C$ contains a
simple projective object $W$. Then $W\otimes W^*$ is
semisimple and projective, so its direct summand $\one$
is projective. Hence $\C$ is semisimple.
The converse is clear.
\end{proof}

Integrality alone does not suffice in
Theorem~\ref{thm:braided-projective}. The representation category
of Sweedler's four-dimensional Hopf algebra admits a symmetric
braiding \cite[Example~8.3.7]{EGNO}. Its two simple objects are
invertible and have two-dimensional projective covers. Thus
this category has the Chevalley property but no simple projective
objects.

\begin{lemma}\label{lem:pivotalization-grading}
Let $\C$ be a unimodular finite tensor category of odd integer
Frobenius--Perron dimension $n$. For any faithful
$\mathbb Z/2$-grading $\tC=\tC_+\oplus\tC_-$, the forgetful
functor $F\colon\tC\to\C$ restricts to a tensor equivalence
$\tC_+\simeq\C$.
In particular, if $\C$ is not pivotal, then
$\Aut_\otimes(\Id_{\tC})$ has odd order.
\end{lemma}

\begin{proof}
Since $\FPdim\tC_+=n$ is odd and $\sgn$ has order $2$,
Lagrange's theorem implies that $\sgn$ belongs to $\tC_-$.
Tensoring with $\sgn$ interchanges the two components
without changing the underlying object. Hence the
surjectivity of $F$ implies that of its restriction
to $\tC_+$.
Since $\FPdim\tC_+=\FPdim\C$, this restriction is
a tensor equivalence
\cite[Proposition~6.3.4]{EGNO}.

Suppose now that $\Aut_\otimes(\Id_{\tC})$ has even order.
Then it contains an involution defining a faithful
$\mathbb Z/2$-grading of $\tC$. By the first part of the lemma,
$\C$ is therefore tensor equivalent to the pivotal category
$\tC_+$, and hence is pivotal.
\end{proof}

\begin{theorem}[\textbf{= Theorem~C}]\label{thm:pivotality-criterion}
Let $\C$ be a unimodular finite tensor category of odd integer
Frobenius--Perron dimension $n$.
If $\Zc(\C)$ contains a simple projective object $W$ with
$\gcd(\FPdim W,n)=1$, then $\C$ admits a pivotal structure.
\end{theorem}

\begin{proof}
By Proposition~\ref{prop:integrality}, $\C$ is integral,
and hence so is its pivotalization $\tC$.
Its center $\D=\Zc(\tC)$ is therefore integral as well,
with $N=4n^2$.

Thus the results of Section~\ref{sec:identity} apply to $\D$
with its induced pivotal structure. 

By Lemma~\ref{lem:centralizer-pivotalization},
$W$ lifts to a simple projective $V\in\D_+$ with
$d_V=\FPdim W$.
Recall that the tensor involution $\eta$ of $\Id_\D$ defined by
monodromy with $s$ acts by $+1$ on $\D_+$ and by $-1$ on $\D_-$.
By \eqref{eq:sign-character}, the central character $\chi=\omega_V$
satisfies $\chi(s)=-\eta(V)=-1$.
On the other hand, the Frobenius--Perron object
$Q_0$ defined by \eqref{eq:distinguished-projective}
satisfies $\omega_{Q_0}(s)=\FPdim s=1$.
Hence $\eta(Q_0)=-1$, so $Q_0\in\D_-$.

By Proposition~\ref{prop:codegree-identity}, $\chi(Q_0^*)\ne0$.
Since $\eta(Q_0^*)=-1$, the twist $\eta\chi$ of $\chi$ differs
from $\chi$. Thus $\chi(E_{\eta\chi})=0$ by \eqref{eq:orthogonality}.

Let $S$ contain one representative of each pair
$\{L,s\otimes L\}$ in $\Irr(\D_+)$, as in the proof of
Theorem~\ref{thm:braided-projective}. Then
\[
f_V=\chi(E_\chi+E_{\eta\chi})
=2\sum_{L\in\Irr(\D_+)}\chi(L^*)\chi(P_L)
=4\sum_{L\in S}\chi(L^*)\chi(P_L).
\]
Indeed, the terms in $\D_-$ cancel, while tensoring with $s$
changes the sign of both factors in each remaining summand
since $\chi(s)=-1$ and $P_{s\otimes L}\cong s\otimes P_L$.
Thus $f_V/4$ is an algebraic integer.
Since $\gcd(d_V,n)=1$, Proposition~\ref{prop:arithmetic},
with $c=4$, gives $\xi\in\Aut_\otimes(\Id_\D)$ such that
\[
\chi(L)=\xi(L)d_L,\qquad L\in\Irr(\D).
\]
In particular, $\xi(s)=-1$.

Evaluation at $s$ therefore maps $\Aut_\otimes(\Id_\D)$
onto $\{\pm1\}$, and its kernel contains the involution $\eta$
by \eqref{eq:sign-character}. By Lemma~\ref{lem:monodromy},
$4$ divides $|\operatorname{Inv}(\D)|$.
The image of the forgetful homomorphism
\[
\operatorname{Inv}(\D)\longrightarrow\operatorname{Inv}(\tC)
\]
has order dividing $2n$ by Lagrange's theorem
\cite[Theorem~7.17.6]{EGNO}. Since $n$ is odd, the kernel
$\Aut_\otimes(\Id_{\tC})$ of the forgetful homomorphism
has even order. Thus $\C$ is
pivotal by Lemma~\ref{lem:pivotalization-grading}.
\end{proof}

\begin{corollary}\label{cor:prime-pivotality}
Every finite tensor category $\C$ of prime Frobenius--Perron
dimension admits a pivotal structure.
\end{corollary}

\begin{proof}
If $\C$ is semisimple, it is pivotal by
\cite[Corollary~9.6.6]{EGNO}.
Otherwise, by Corollary~\ref{cor:prime-dimension},
$p=\FPdim\C$ is odd and $\C$ is unimodular.
Applying Theorem~\ref{thm:braided-projective} to $\Zc(\C)$,
of Frobenius--Perron dimension $p^2$, we obtain a simple
projective object $W$.
By the dimension formula, $\FPdim W<p$. Since $\Zc(\C)$
is integral, $\gcd(\FPdim W,p)=1$. Thus $\C$ is pivotal
by Theorem~\ref{thm:pivotality-criterion}.
\end{proof}

\section{Proof of the main theorem}\label{sec:main-proof}

\begin{proof}[Proof of Theorem~A and Corollary~\ref{cor:quasihopf}]
Let $\C$ be a finite tensor category of prime
Frobenius--Perron dimension $p$. By
Corollary~\ref{cor:prime-pivotality}, it admits a pivotal
structure $j$. Suppose that $\C$ is not semisimple.
By Corollary~\ref{cor:prime-dimension}, $\C$ is integral.
Equip $\D=\Zc(\C)$ with the pivotal structure induced by $j$.

Recall that $\D$ is factorizable
\cite[Proposition~8.6.3]{EGNO} and
$\FPdim\D=p^2$ \cite[Theorem~7.16.6]{EGNO}.
Since the forgetful functor $\D\to\C$ preserves
Frobenius--Perron dimensions, $\D$ is integral. 

By Corollary~\ref{cor:prime-dimension}, every invertible
object of $\D$ is isomorphic to a pair $(\one,\sigma)$,
where the half-braiding $\sigma$ is necessarily trivial
since $\Aut_\otimes(\Id_\C)=1$.
Thus Lemma~\ref{lem:monodromy} gives
\[
\Aut_\otimes(\Id_\D)\cong\operatorname{Inv}(\D)=1.
\]

As in the proof of Corollary~\ref{cor:prime-pivotality},
we have $d_V<p$ and hence $\gcd(d_V,p^2)=1$ for every
$V\in\Pi$. Thus Proposition~\ref{prop:arithmetic},
with $c=1$, gives $\omega_V=\FP$ for all $V\in\Pi$.

By Proposition~\ref{prop:nonzero-codegree},
the Frobenius--Perron object $Q_0$ is the
only simple projective object of $\D$ up to isomorphism.
Hence $J^2=\Bbbk q_{Q_0}$ by \eqref{eq:projective-ideal-square},
and $E_\FP=p^2q_{Q_0}$ by \eqref{eq:codegree-idempotent}.
Recall that $d_0=\FPdim Q_0$.
Since \([Q_0]^2\in J^2\) and \(\mathrm{FP}(q_{Q_0})=1\), evaluating at \(\mathrm{FP}\) gives
\[
[Q_0]^2=d_0^2q_{Q_0}
=\frac{d_0^2}{p^2}\sum_{U\in\Irr(\D)}d_U[P_U].
\]
Comparing the coefficients of $[Q_0]$ on both sides, we obtain
\[
[Q_0\otimes Q_0:Q_0]
=\frac{d_0^3}{p^2}\in\mathbb Z.
\]
This is impossible since $0<d_0<p$.

Thus $\C$ is semisimple. It is pointed by
\cite[Corollary~8.30]{ENO05}, and hence equivalent to
$\Vec^\omega_{\mathbb Z/p}$, proving Theorem~A.
Corollary~\ref{cor:quasihopf} follows immediately from
Theorem~A and \cite[Corollary~9.14.6]{EGNO}.
\end{proof}


\end{document}